\documentclass{amsart}

\usepackage
  { aliascnt
  , dsfont
  , amsthm
  , amssymb
  , amsmath
  , amsrefs
  , hyperref
  , scalerel
  , tikz
  , xstring
  , todonotes
  , theorems
  , beads
  }

\DeclareMathOperator{\Aut}{Aut}
\DeclareMathOperator{\Out}{Out}
\DeclareMathOperator{\out}{od}
  
\author[]{
  \'Eamonn Olive
}
\address{Department of Mathematics, CUNY Graduate Center, New York,
NY 10016}
\email{eamon.olive89@gc.cuny.edu}

\title[New lower bounds on the growth of automorphic orbits of $F_r$]{
New lower bounds on the growth of automorphic orbits of free groups
}
\begin{document}
\begin{abstract}
    A conjecture of Puder and Wu posits that the number of cyclic words automorphic to $w$ in a free group of rank $r$ is approximately $\sqrt[\mu]{2r-3}$, for a certain value $\mu$ determined by $w$.
    We show that, while such a lower bound exists, there are families of words which grow faster than the conjecture allows.
    We offer a replacement for the conjecture as well as some partial results towards confirming or denying the new conjecture.
\end{abstract}
\maketitle

\section{Background}
We concern ourselves with the orbits of two group actions:
\begin{enumerate}
    \item\label{itm:orbits} The action of $\Aut(F_n)$ on $F_n$
    \item\label{itm:corbits} The action of $\Out(F_n)$ on conjugacy classes of $F_n$
\end{enumerate}
Orbits of \autoref{itm:orbits} we will refer to as \textit{automorphic orbits} or more simply as \textit{orbits}.
Orbits of \autoref{itm:corbits} we will refer to as \textit{cyclic automorphic orbits} or simply \textit{cyclic orbits}.
We call them ``cyclic orbits'' because we can represent a conjugacy class in a free group as a cyclic word.
A cyclic word is a circular sequence of symbols such that no symbol is followed by its inverse symbol.
Cyclic words differ from cyclically reduced words in that a cyclically reduced word is not fixed by rotation of its symbols.
In a topological perspective, cyclic words do not have a base point; they can be thought of as analogous to free homotopy classes.

Importantly, these cyclic words also endow a notion of length for conjugacy classes.
The length of a conjugacy class, $\left|[w]\right|$, is simply the number of symbols in the cyclic word representing it.
Or equivalently the length of any cyclically reduced word in $[w]$.

Our efforts will focus on the following question:
\begin{question}\label{q:main}
    For a given $w\in F_r$, how many cyclic words are there in the cyclic orbit of $w$ of length less than $n$?
\end{question}
It is not a formal question, but rather a direction of investigation that we would like to know more about.
So we will start by approaching this question with a coarse perspective.
Asking not for the specific exact number, but for the big picture.
Our particular notion of coarse growth is ``exponential growth rate''\footnote{
Exponential growth rate is defined differently but equivalently in \cite{puder_growth_2014}.
}:
\begin{definition}
    For some set of elements $X$ with a sense of length of elements $|\cdot| : X\to \mathbb N$.
    Let $X_n = \{w\in X: |w|\leq n\}$.
    We say the {\it exponential growth rate} of $X$ is
    \[
      \inf \left\{b : |X_n|\in O(b^n)\right\}
    \]
    If none exists then we say that $X$ grows {\it super exponentially} and thus does not have an exponential growth rate.
\end{definition}

Now in \cite{puder_growth_2014}, the authors provide two conjectures about the exponential growth rate, a strong conjecture about cyclic orbits, and a weak conjecture about orbits.

The stronger conjecture is as follows:
\begin{definition}
    For $w$ a word in a free group $F_\Sigma$, let $\mu(w)$ be the minimum number of times $x^{\pm 1}$ appears as a subword in any word automorphic to $w$ for any $x\in\Sigma$.
    Note that the value of $\mu(w)$ is independent of the choice of $x$.
\end{definition}
We will write simply $\mu$ when $w$ is obvious from context.
\begin{conjecture}[\cite{puder_growth_2014}*{Qst.\ 5.4}]\label{conj:strong}
    Suppose that $w\in F_r$.
    The exponential growth rate of the cyclic orbit of $w$ is at most $\sqrt[\mu]{2r-3}$.
\end{conjecture}

The weak conjecture, which is restated as an open problem in its own right in \cite{kapovich_combinatorial_2026}, is as follows:
\begin{problem}[\cite{kapovich_combinatorial_2026}*{F40}, \cite{puder_growth_2014}*{Qst.\ 5.4}]\label{conj:weak}
    Suppose $w\in F_r$ is a non-trivial, non-primitive element.
    Is the exponential growth rate of the orbit of $w$ $\sqrt{2r-1}$?
\end{problem}


This conjecture is indeed weaker than \autoref{conj:strong}.
If the exponential growth rate of the cyclic orbit falls below $\sqrt{2r-1}$, then the growth of the entire orbit is dominated by conjugates of short elements, yielding an overall growth rate of $\sqrt{2r-1}$.
Thus \autoref{conj:strong} would imply \autoref{conj:weak}, since $\mu=1$ if and only if $w$ is primitive or trivial.

We will construct a counter-example to the strong conjecture as well as some useful bounds.
The weak conjecture will still stand.
We will neither prove nor disprove it.
It is our opinion that the weak conjecture is very likely true.

\section{Whitehead's algorithm}

In this section we will provide a path to Whitehead's algorithm for determining automorphic equivalence in free groups.
The algorithm itself will not be very important, but we will make heavy use of the concepts introduced and the lemmata Whitehead provides.

For reference we suggest \cite{higgins_equivalence_1974}, as well as Whitehead's original papers \cites{whitehead_certain_1936,whitehead_equivalent_1936}.
All the results in this section can be found in those, but we have adjusted the wording to our liking.

First we will provide some common vocabulary which we will make use of:
\begin{itemize}
    \item
    A {\it basis} for a free group is a generating set of the minimum possible size.%
    \footnote{A more complex definition exists for free groups which are not finitely generated, but we will only deal with finitely generated free groups so this is sufficient.}
    \item
    We will consider free groups to have a standard basis with which we are working in order to define concepts like length.
    We will call an element of this standard basis a {\it generator}.
    \item
    We will call the generators and their inverses {\it letters}.
    Equivalently these are words of length 1.
    \item
    We will consider words to be reduced in all cases.
    When we discuss {\it words} we take word to mean a string of letters in which no letter is followed directly by its inverse.
    Each element of a free group corresponds naturally to exactly one word.
    We will not distinguish between elements and their corresponding words.
\end{itemize}

\begin{definition}
    For a given cyclic word $w\in F_r$ the {\it Whitehead graph} of $w$ is a graph whose vertices are labeled by letters of $F_r$ and whose edges are labeled with positive integers.

    There will be one vertex for every letter, and the edge between $x$ and $y$ will have label corresponding to the number of times $xy^{-1}$ or $yx^{-1}$ appear in $w$.
    If an edge would be labeled 0 we remove it.
\end{definition}

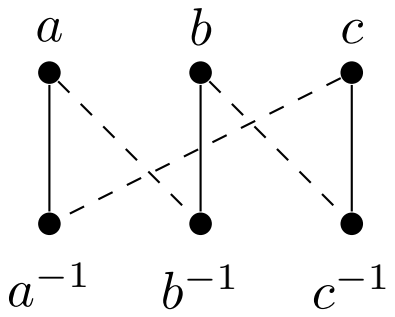
\begin{figure}[ht]
\caption{The Whitehead graph of $a^3b^3c^3$.
To reduce clutter edges with weight 1 are indicated with dashing and weight 2 are solid.}
\begin{tikzpicture}
  \begin{scope}[every node/.style={fill=black,circle,inner sep=1.5}]
    \clip(-0.5,-1)rectangle(2.6,2);
    \foreach \n/\l in {1/a,2/b,3/c}{
      \fill(\n-1,0)node[label={[yshift=-2.5em] $\l^{-1}$}](X\n){};
      \fill(\n-1,1)node[label=$\l$](x\n){};
      \draw(x\n)--(X\n);
    }
    \fill(-1,1)node(xk){};
    \draw[dashed](x1)--(X2) (x2)--(X3) (x3)--(X1);
  \end{scope}
\end{tikzpicture}
\label{fig:Whw_1}
\end{figure}

\begin{example}
    For the Whitehead graph of $a^3b^3c^3$ see \autoref{fig:Whw_1}.
\end{example}

\begin{remark}
    If $w$ is a cyclic word in $F_r$, then the length of $w$ is equal to the sum of the edge labels of its Whitehead graph.
\end{remark}

\begin{definition}\label{type 2}
    Let $X$ be a subset of the letters of $F_r$ and let $y$ be a letter of $F_r$ such that $y\notin X$ and $y^{-1}\notin X$.

    We define the $F_r$-automorphism
    \[
    \varphi_{X,y} = \prod_{x\in X} (x\mapsto xy)
    \]
    We call such automorphisms {\it Whitehead automorphisms of type 2}.
\end{definition}

Note that this is well defined because all such automorphisms $x\mapsto xy$ for fixed $y$ commute.

\begin{definition}\label{type 1}
    An automorphism $\varphi$ is a {\it Whitehead automorphism of type 1} if the image of every letter of $F_r$ under $\varphi$ is a letter.
\end{definition}

\begin{definition}
    We say the set of {\it Whitehead automorphisms}, written $W_r\subseteq \Aut(F_r)$, is all Whitehead automorphisms of type 1 and 2.
\end{definition}

Now we will give a key observation which will be key to our work.

\begin{observation}\label{obs:wh length change}
    For $w\in F_r$ we can determine the length of $\varphi_{X,y}(w)$ from the Whitehead graph of $w$.
    In particular
    \[
      |\varphi_{X,y}(w)| = |w| + k - 2s
    \]
    where $k$ is the sum of all edges between $X$ and its complement in the Whitehead graph of $w$, and $s$ is the sum of all edges between $X$ and $y$.
\end{observation}

\begin{definition}
    We call a word $w\in F_r$ {\it Whitehead minimal} if there is no shorter word automorphic to $w$.
\end{definition}

It is clear that if there is a Whitehead automorphism reducing the length of $w$, then $w$ cannot be Whitehead minimal.
However, the converse also holds.
If no Whitehead automorphism reduces the length of $w$, then $w$ is in fact minimal.
This is one part of Whitehead's peak reduction lemma.

\begin{lemma}[Whitehead's peak reduction lemma]\label{lem:peak reduction}
    Let $w$ be a cyclic word in $F_X$.
    \begin{itemize}
    \item 
    If $w$ is not Whitehead minimal, then there exists a Whitehead automorphism $\varphi_{X,y}$, such that $|\varphi_{X,y}(w)| < |w|$.
    \item 
    If $w$ and $v$ are both Whitehead minimal cyclic words in the same automorphic orbits, then there exists a sequence of Whitehead automorphisms $\varphi_0,\dots,\varphi_n\in W_X$, such that $\varphi_n\circ\cdots\circ \varphi_0(w)=v$ and $|\varphi_i\circ\cdots\circ\varphi_0(w)| = |\varphi_{i+1}\circ\varphi_i\circ\cdots\circ\varphi_0(w)|$ for each $i$.
    \end{itemize}
\end{lemma}

We will highlight two facts:
\begin{itemize}
\item
A result of this is that we can determine whether a word is Whitehead minimal from its Whitehead graph.
\item
There exists an algorithm, originally due to Whitehead (\cites{whitehead_certain_1936,whitehead_equivalent_1936}) but subsequently modified, which finds a Whitehead minimal word in the orbit of $w$.
This works by repeatedly applying Whitehead automorphisms until reduced.
Each application takes $O(|w|)$ time and at most $O(|w|)$ applications, thus it takes at most quadratic time in $|w|$.
\end{itemize}

\section{Computing \texorpdfstring{$\mu(w)$}{mu of w}}

Part of our work here is reporting a counter-example to \autoref{conj:strong}.
Doing so will require us to prove that our putative counter-example has a particular $\mu$ value.
The way we will do that is to provide an algorithm for computing $\mu$.
Our algorithm emanates from a nice little lemma.

\begin{lemma}\label{lem:mu finder}
   If $w\in F_r$ is Whitehead minimal, then there is a letter $x$ such that the number of times $x^\pm$ appears in $w$ is $\mu(w)$.
\end{lemma}

This easily gives us an algorithm for finding $\mu(w)$.
We can minimize the word by the standard algorithm.
Once we have the Whitehead minimal word computation of $\mu(w)$ is direct by \autoref{lem:mu finder}.

\begin{proof}[Proof of \autoref{lem:mu finder}]
  Let $w$ be a word which is witness to its $\mu$ value.
  That is there is $x$ such that $\mu(w)$ is the number of times $x^\pm$ appears in $w$.
  By \autoref{lem:peak reduction}, we have a sequence of Whitehead automorphisms $\varphi_0,\dots,\varphi_n$ taking $w$ to a Whitehead minimal word, none of which increases the length when applied in sequence.
  Since a Whitehead automorphism of \hyperref[type 2]{the second type} only adds new letters of one type (a generator and an inverse), each automorphism must reduce the number of times that generator appears and leave all other generators unchanged.
  Since, by our assumption, $x^\pm$ appears in $w$ $\mu(w)$ times, it cannot be that any $\varphi_i$ changes the number of times $x^\pm$ appears.
  
  Whitehead automorphisms of \hyperref[type 1]{the first type} only permute the generators, so while the number of $x^\pm$ subwords may change, there will always be some generator (whichever one is sent to $x$ or $x^{-1}$) which is witness to the $\mu$ value.

  Thus, by induction, every Whitehead minimal word in the orbit of $w$ is witness to the $\mu$ value of $w$.
\end{proof}

\section{A lower bound}

In this section we will demonstrate two lower bounds on the exponential growth rate of a cyclic orbit.
The first is exactly the lower bound for \autoref{conj:strong}.
Although not shown explicitly in \cite{puder_growth_2014}, it was likely the impetus for the conjecture and thus known to the authors.
The second lower bound is novel and will be used to demonstrate a counter-example to \autoref{conj:strong}.
Further then we will provide a lower bound which unites these two.

\begin{proposition}\label{prop:mu}
    Suppose that $w\in F_r$.
    The exponential growth rate of the cyclic orbit of $w$ is at least $\sqrt[\mu]{2r-3}$.
\end{proposition}
We will not prove this directly, to avoid needless repetition.
The proof strategy of \autoref{prop:eta}, which we will see shortly, works to show this claim.
For those interested of formal correctness, this proposition (as well as \autoref{prop:eta}) will be a corollary of the later \autoref{lem:gen bound}, which we prove using a generalized version of this strategy.

\begin{definition}
    Consider a free group $F_X$.
    For $x\in X$, let $\eta'$ be a function which takes a cyclic word $w$ and counts the number $x$ syllables in $w$.
    Let $\eta(w)$ be the minimum of $\eta'$ over the cyclic orbit of $w$.
\end{definition}
 Note that the value of $\eta(w)$ is independent of the choice of $x$.

\begin{proposition}\label{prop:eta}
    Suppose that $w\in F_r$ is not a power of a primitive word.
    The exponential growth rate of the cyclic orbit of $w$ is at least $\sqrt[2\eta]{2r-3}$.
\end{proposition}
\begin{proof}
    Assume without loss of generality that $w$ is witness to its $\eta$ value.
    That is, for some letter $x$ there are $\eta(w)$ $x$ syllables in $w$.

    Now let $Y$ be the generators of $F_r$ other than $x$, and $v$ be an arbitrary word in $F_Y$.
    Consider the automorphism $\varphi_v$ which conjugates $x$ by $v$ and behaves identically on $Y$.
    The length of $\varphi_v(w)$ is bounded above by $2\eta|v| + |w|$ in terms of $v$, this is $2\eta|v| + O(1)$.

    Now we claim that we can recover $v$ from $\varphi_v(w)$ with positive asymptotic probability.
    Consider the segments of $w$ between $x$ syllables.
    The effect of $\varphi$ is that each of these segments is conjugated by $v^{-1}$.
    In order for two $v$ to give the same result, this conjugation must have the same effect.
    In other words $v$ must have a prefix $p$ such that each segment is a power of $p$.
    Thus if we impose the restriction on $v$ that it not have the prefix of $p$, we can recover $v$ from $\varphi_v(w)$.

    The exponential growth rate of words in $F_Y$ barring a prefix is $2r-3$.
    Thus we have shown that there are at least $C\cdot (2r-3)^{n/2\eta}$ cyclic words of length at most $n$ in the orbit of $w$ for some fixed constant $C$.
    Thus the exponential growth rate of the cyclic orbit of $w$ is at least $\sqrt[2\eta]{2r-3}$.
\end{proof}

Now we will construct our counter example.

\begin{lemma}\label{lem:counter-example mu}
  For $n\in \mathbb N^+$,
  \[
    \mu(a^nb^nc^n) = n
  \]
\end{lemma}
\begin{proof}
    If $n=1$ the claim is trivial.
    Thus it suffices to show that $w=a^nb^nc^n$ is Whitehead minimal when $n>1$, and apply \autoref{lem:mu finder}.
    By the \hyperref[lem:peak reduction]{peak reduction lemma}, if $w$ is not minimal then there is some Whitehead automorphism which reduces its length.
    We will show then that there is no Whitehead automorphism which reduces the length of $w$.

    Whitehead automorphisms of \hyperref[type 1]{the first type} never change the length of a word and thus can be discarded.
    For Whitehead automorphisms of \hyperref[type 2]{the second type}, let $y=b$ without loss of generality.
    There must be some cancellation of the $b^n$ in $w$.
    There is only one opportunity to do so.
    $a$ must map to $ab^{-1}$ or $bab^{-1}$, which cancels 1 of the existing $b$ letters from the word.
    The former introduces $n-1$ new $b^{-1}$ terms between $a$ letters in $w$, a situation which is irrecoverable, because there is no adjacent letters to cancel these new terms.
    Thus $a\mapsto bab^{-1}$.
    This alone does not decrease the length, it has the effect on $w$ of $a^nb^nc^n\mapsto ba^nb^{n-1}c^n$.
    Thus we must use $c$ to cancel the introduced $b$.
    Similar to $a$ we now have that $c$ must map to either $cb^{-1}$ or $bcb^{-1}$ to cancel the $b$.
    The former introduces $n-1$ new $b^{-1}$ terms, and the latter introduces a new $b$ term.
    Either way we are out of options.

    Thus $a^nb^nc^n$ is Whitehead minimal when $n>1$.
\end{proof}

\begin{proposition}
    $w=a^nb^nc^n$ is a counter example to \autoref{conj:strong} when $n\geq 3$.
\end{proposition}
\begin{proof}
   By \autoref{lem:counter-example mu}, $\mu(w) \geq 3$, however $\eta(w)=1$.
   Thus the conjecture posits that the cyclic orbit of $w$ has exponential growth rate no greater than $\sqrt[3]{3}$, however \autoref{prop:eta} shows it is at least $\sqrt{3}$.
\end{proof}

We now have two strategies for finding growth.
In our next result we will unify these in a single strategy.

\begin{definition}
    Suppose $X$ is a set of letters in $F_r$ and $w$ is a cyclic word in $F_r$.
    The out degree of $X$, $\out_X(w)$ is the sum of all edges in the Whitehead graph of $w$ with exactly one endpoint in $X$.
\end{definition}

We will make a useful little observation about out degree

\begin{lemma}\label{lem:out degree preservation}
    Suppose $X$ is a set of letters in $F_r$ and $w$ is a cyclic word in $F_r$.
    For any letter $y$ such that $y\notin X\cup X^{-1}$,
    \[
      \out_X(\varphi_{X,y}(w)) = \out_X(w)
    \]
\end{lemma}
\begin{proof}
  By symmetry it is sufficient to show
  \[
    \out_X(\varphi_{X,y}(w)) \leq \out_X(w)
  \]
  Now by a simple counting argument the sum of the degrees of all $X$ vertices in the Whitehead graph of $w$ is the sum of the number of times $\ell^{\pm 1}$ appears in $w$ for each $\ell \in X$.\footnote{Note that if $\ell$ and $\ell^{-1}$ appear in $X$, then $\ell^{\pm 1}$ letters are counted twice.}

  This sum does not change when we apply $\varphi_{X,y}$ since this automorphism only introduces $y^{\pm1}$ letters and their cancellation cannot induce any new cancellation between other letters.
  Thus in order for the out degree to increase, the internal edge sum of $X$ must decrease.
  This edge sum is the number of subwords (possibly overlapping) of the form  $x_1x_2^{-1}$ for $x_1,x_2\in X$.
  However each of these subwords is preserved under $\varphi_{X,y}$, thus the internal edge sum of $X$ is unchanged.
\end{proof}

\begin{lemma}\label{lem:gen bound}
    Suppose that $X$ is a set of letters in $F_r$ and $w$ is a cyclic word in $F_r$.
    Let $p$ be the number of letters $y\in F_r$ such that $y\notin X$ and $y^{-1}\notin X$.

    $w$ has exponential growth rate at least
    \[
    (2p-1)^{\out_X(w)^{-1}}
    \]
    supposing $\out_X(w)\neq 0$.
\end{lemma}
\begin{proof}
  First we will discard a special case.
  If $p=1$, then our claim is that the exponential growth rate of $w$ is at least 1.
  This follows trivially from the fact that $w$ is in its own cyclic orbit, and thus every ball of radius at least $|w|$ contains at least $1$ element, and so the exponential growth rate is bounded below by $1^n=1$.
  
  Our proof strategy will be describe a method to take a word $v\in F_p$ and create an automorphism $\psi_v : F_r\to F_r$, such that the length of $\psi_v(w)$ is bounded by a linear function of $|v|$.
  And specifically we want $|\psi_v(w)|\leq \out_X(w)|v|+O(1)$.
  Then we will show that we can recover $v$ from $\psi_v(w)$ asymptotically almost surely.

  Our choice of $\psi_v$ is the following:
  First associate the generators of $F_p$ with the generators of $F_r$ which are not in $X$ and do not have an inverse in $X$.
  Thus we consider $v$ as a word in $F_r$, and in particular one which contains no letters in $X$.
  Iterate over $v$ from right to left, and for each letter $\ell$ apply the Whitehead automorphism $\varphi_{X,\ell}$.
  The resulting composition of Whitehead automorphisms is our $\psi_v$.

  Applying \autoref{lem:out degree preservation} inductively we get that each application of a Whitehead automorphism increases the length by at most $\out_X(w)$.
  Thus the final length is bounded above by $\out_X(w)|v|+|w|$.

  Now we wish to show that we can recover $v$ from $\psi_v(w)$ for almost all $v$.
  First we simplify the problem a bit.
  Note that $\{\psi_v:v\in F_p\}$ forms a group under composition with $\psi_{v_1}\circ\psi_{v_2}=\psi_{v_1v_2}$.
  Thus $\psi_{v_1}(w)=\psi_{v_2}(w) \iff \psi_{v_2^{-1}v_1}(w)=w$.
  So we will show that $\psi_v(w)\neq w$ for asymptotically almost all $v$.

  Consider the effect of $\varphi_{X,y}$ on the Whitehead graph of $w$.
  Recalling \autoref{obs:wh length change}, we see that the length of a word under the effect of $\varphi_{X,y}$ is determined by the portion of $\out_X$ provided by connections from $X$ to $y$.
  If it is more than half the word decreases in length, if it is half the word remains the same length, et cetera.

  Thus, supposing that $\varphi_{X,y}$ increases the length of a word, it must introduce more $y^{\pm 1}$ letters which do not cancel than ones that do.
  This results $\out_X$ of $\varphi_{X,y}(w)$ primarily coming from edges from $X$ to the $y$ vertex.
  This in turn means that the only following Whitehead automorphism which does not increase the length is $\varphi_{X,y^{-1}}$.
  Thus, if there is an increasing Whitehead automorphism, it must only be followed by more increasing automorphisms.
  Furthermore, if there is an increasing automorphism there must be a decreasing automorphism (somewhere before it naturally).
  These facts actually rule out length increasing steps altogether.
  Note that if $\psi_v$ has an increasing step, then it must start with a decreasing step and end with an increasing step.
  However $\psi_v^2(w)=w$ and so $\psi_v^2$ must have these same properties.
  Thus $\psi_v$ must not increase the length when applied serially to $w$.

  We can also see that for any word, there are at most two choices for $y$ such that $\varphi_{X,y}$ preserves the length.
  Thus if we are constructing a $v$ of (reduced) length $n$ such that $\psi_v(w)=w$, we have at most two choices for the first letter of $v$, and for every subsequent letter we have at most one choice.
  We only have one choice for subsequent letters because the inverse of the last Whitehead automorphism applied must not change the length of the word.
  Applying this automorphism would mean our $v$ is not a reduced word.

  Thus we have that the $F_p$ subgroup of $v$ such that $\psi_v(w)=w$, has exponential growth rate 1.
  Since $p>1$, this is negligible within $F_p$.

  Thus we can recover $v$ from $\psi_v(w)$ asymptotically almost surely.
\end{proof}

Both $\mu$ and $2\eta$ are special cases of the above.

\begin{definition}
    Suppose $w$ is a cyclic word in $F_r$.
    Let $\xi_{i,j}(w)$ for $i,j>0$ and $i+j\leq r$ be the minimal out degree over the orbit of $w$ for $X$ consisting of $i$ singletons and $j$ inverse pairs.
\end{definition}

Now, 
\begin{itemize}
\item $\mu(w)=\xi_{1,0}(w)$
\item $2\eta(w)=\xi_{0,1}(w)$\footnote{Unless $w$ is a primitive power in which case $\xi_{0,1}=0$ and $2\eta=2$. However, this case is excluded from both results.}
\end{itemize}
and \autoref{lem:gen bound} can be restated:

\begin{theorem}\label{thm:gen bound}
    Suppose $w$ is a cyclic word in $F_r$, and $\xi_{i,j}(w)\neq 0$.
    $w$ has exponential growth rate at least
    \[
    (2r-1-2i-2j)^{\xi_{i,j}(w)^{-1}}
    \]
\end{theorem}

Now this appears to give us a breadth of new bounds which we might consider.
However many of them are not useful.

\begin{lemma}
    Suppose $w$ is a cyclic word in $F_r$.
    For all $i\in \{1,\dots,r\}$ and $j\in \{0,\dots, r\}$,
    \[
      \mu(w)\leq \xi_{i,j}(w)
    \]
\end{lemma}
\begin{proof}
    Suppose without loss of generality that $w$ is witness to its $\xi_{i,j}$ value.
    Then there is a set of letters $X$, with out degree $\xi_{i,j}$, which contains an $x$ but not its inverse.
    Let $X'=X\setminus \{x\}$.

    Now we will apply the Whitehead automorphism $\varphi=\varphi_{X',x}$.
    In this case we add an $x^\pm$ for every edge between $X'$ and the complement of $X$, we remove an $x^\pm$ for every edge between $X'$ and $x$.
    The initial number of $x^\pm$ letters is the out degree of $x$.
    Thus the number of $x^\pm$ letters remaining is exactly $\out_X(w)$, there is one $x^\pm$ for every edge between $X'$ and the complement of $X$, and one edge for every edge between $x$ and the complement of $X$.

    Thus $\mu(w)$ is at most $\out_X(w)=\xi_{i,j}$.
\end{proof}

This shows us that the only values worth checking are $\xi_{1,0}=\mu$ and $\xi_{0,j}$.

\begin{conjecture}\label{conj:replacement}
    Suppose $w$ is a cyclic word.
    The exponential growth rate of the cyclic orbit of $w$ is exactly
    \[
    \max \left\{\sqrt[\mu]{2r-3},\max_{\xi_{0,j}\neq 0} \sqrt[\xi_{0,j}]{2r-2j-1}\right\}
    \]
\end{conjecture}

We do not have tremendous faith in this conjecture.
However, we figure it is better to be bold.
This article is evidence in favor of the idea that people likely are more inclined to disprove a conjecture than provide a partial answer to a question.

\section{Further questions}
As is natural with this sort of thing, resolving one question naturally raises more.

To begin, the broader question still remains:
\begin{question}
    For an arbitrary word $w\in F_r$, what is the exponential growth rate of its cyclic orbit?
\end{question}

We offer \autoref{conj:replacement} as a replacement to \autoref{conj:strong}, now struck down.

%

Currently an obstacle we have is that $\xi_{0,j}(w)$ is not easy to conclusively determine.
We have shown that $\mu(w)$ is easy to determine.
We would like to extend that to $\xi_{0,j}$ as well.

\begin{problem}
    Provide an algorithm to compute $\xi_{0,j}(w)$ for an arbitrary $w$.
\end{problem}

We will note that there certainly are words for which $\eta(w)$ is not witnessed by a Whitehead minimal word.
\begin{example}
   Let $w=b^3aba^2ba^3ba^4\in F(a,b)$.
   $\eta'(w)=4$ but $\eta'(v)=5$ of every Whitehead minimal $v$ in the cyclic orbit of $w$.
\end{example}

Of course in this paper immediately after providing an algorithm to compute $\mu$, we demonstrated that $\mu$ was not as important as one might have hoped.
A reasonable concern is that until we can resolve the question we will not know whether determining $\xi_{0,j}$ is even interesting.

We will give two reasons to be interested in $\xi_{0,j}$.
The first is that learning about $\xi_{0,j}$, we can probably make progress towards the conjecture.
After all, that is what this paper has done.

The second motivation is the following proposition:

\begin{proposition}
    If $v$ is a cyclically reduced word automorphic to $w$, then, for $j<r$, $v$ contains at most $\xi_{0,j}(w)/2+1$ disjoint primitivity-blocking words.
\end{proposition}

This is a direct consequence of \cite{koch-hyde_orbit-blocking_2026}*{Thm.\ 7.3}.
This means that an algorithm, in particular a fast algorithm, would be useful for producing orbit-blocking words as described in \cite{koch-hyde_orbit-blocking_2026}.

More broadly we believe there is a particularly tight connection between orbit-blocking words and the growth rate of the cyclic orbit.

Lastly we conjecture that the strong conjecture of Puder and Wu, \autoref{conj:strong}, is almost correct:

\begin{conjecture}
    A word $w\in F_r$ asymptotically almost surely has exponential growth rate:
    \[
    \sqrt[\mu]{2r-3}
    \]
\end{conjecture}

Of course this is pretty hard to prove without first determining the exponential growth rate of all orbits, thus we give the following easier problem:
\begin{conjecture}
    A word $w\in F_r$ asymptotically almost surely:
    \[
    \max_{\xi_{i,j}\neq 0} \sqrt[\xi_{i,j}]{2r-2i-2j-1} = \sqrt[\mu]{2r-3}
    \]
\end{conjecture}
That is to say, for the best strategy of the ones we have described is almost always to choose a set $X$ of size 1.
Of course, if \autoref{conj:replacement} is true, then the two conjectures above are equivalent.

\section{AI disclosure}
The family of words $a^nb^nc^n$ in here was initially suspected to be a counter-example following the results in \cite{koch-hyde_orbit-blocking_2026}.
The author of this paper communicated the conjecture to Emma Dinowitz as part of a separate collaboration.
Emma Dinowitz prompted an unknown large language model with the conjecture, and reported $a^3b^3c^3$ as a counter example to the author of this paper with no further information (e.g.\ no proof of the validity of this counter example).
The proof here was then produced by the author of this paper without any further input from any sort of statistical model.

The author attests that no form of AI was used in this work outside of what is described above.

\bibliography{main}
\end{document}